\documentclass[12pt]{amsart}
\usepackage{amssymb,microtype,tikz}
\calclayout
\newcommand{\Av}{\operatorname{Av}}
\newtheorem{theorem}{Theorem}[section]
\newtheorem{lemma}[theorem]{Lemma}
\newtheorem{corollary}[theorem]{Corollary}
\theoremstyle{definition}
\newtheorem{example}[theorem]{Example}

\colorlet{rulegray}{black!65}
\title[Skew blocks and $1324$-avoiding permutations]{Skew blocks and the generating function for $1324$-avoiding permutations}
\author{Mikl\'os B\'ona}
\date{}
\begin{document}
\begin{abstract}
We prove that there are at least as many skew indecomposable
$1324$-avoiding permutations of length $n+1$ as there are
$1324$-avoiding permutations of length $n$. This gives a short
proof of the nonrationality of the generating function $A(z)$
counting $1324$-avoiding permutations by length. In fact, if $R$
is the radius of convergence of $A(z)$, then $A(R)<2$.
Our proof applies to all patterns $1\oplus q\oplus 1$ for which
$q$ is sum indecomposable and has length at least two.
For each such pattern, if $K_n$ is the number of skew blocks of a
uniformly chosen avoider of length $n$, then even $\mathbb E[2^{K_n}]$
stays bounded. Rationality would imply, by supercriticality, that
$\mathbb E[K_n]$ grows linearly in $n$. We also prove that
in every infinite proper permutation class the ratio of the numbers
of permutations of lengths $n+1$ and $n$ is bounded.
\end{abstract}
\maketitle
\raggedbottom

\section{Introduction}
We say that a permutation $w=w_1w_2\cdots w_n$ \emph{contains} the
pattern $p=p_1p_2\cdots p_k$ if there are $k$ indices
$i_1<i_2<\cdots<i_k$ so that $w_{i_1},w_{i_2},\ldots,w_{i_k}$
are in the same relative order as $p_1,p_2,\ldots,p_k$. Otherwise,
we say that $w$ \emph{avoids} $p$. Let $\Av_n(p)$ denote the number
of permutations of length $n$ that avoid $p$, and let $R_p$ be the
radius of convergence of the generating function
\[
 A_p(z)=\sum_{n\geq 0}\Av_n(p)z^n.
\]

In an earlier paper \cite{bona}, we proved that if $k>2$ and
$\{p_1,p_k\}\ne\{1,k\}$, then $A_p(z)$ is not rational. Our proof
also applied to some patterns for which $\{p_1,p_k\}=\{1,k\}$.
The two shortest patterns to which it did not apply were $1324$
and its reverse, $4231$. As reversing a permutation reverses
every pattern it contains, it suffices to consider the remaining
patterns that start with their smallest entry and end in their
largest entry.

What can we say about such a pattern $p$ if we know the pattern $q$
formed by its entries other than the first and the last? Our main
result, Theorem~\ref{general}, shows that if $q$ is sum indecomposable
and has length at least two, then $A_p(R_p)<2$. In particular,
$A_p(z)$ is not rational. Here we say that $q$ is \emph{sum
indecomposable} if we cannot cut it into two nonempty parts so that
every entry of the first part is smaller than every entry of the
second part.

In order to prove this result, we return to a question that we
studied in \cite{bona}. How many skew blocks does a pattern-avoiding
permutation have?

Recall that if $u$ and $v$ are permutations of lengths $a$ and $b$,
respectively, then their \emph{skew sum} $u\ominus v$ is obtained by
adding $b$ to each entry of $u$, then writing $v$ after the resulting
string. For instance, $231\ominus 12=45312$. A permutation is
\emph{skew indecomposable} if it cannot be written as the skew sum
of two nonempty permutations. Cutting a permutation at every place
at which all entries on the left are larger than all entries on the
right, we obtain its unique decomposition into a skew sum of skew
indecomposable permutations. We call these permutations the
\emph{skew blocks} of our permutation.

Let $\Av_{n,\ell}(p)$ denote the number of $p$-avoiding permutations
of length $n$ that have exactly $\ell$ skew blocks, and let $B_p(z)$
be the generating function for the skew indecomposable $p$-avoiders,
that is,
\[
 B_p(z)=\sum_{n\geq 1}\Av_{n,1}(p)z^n.
\]
We will first prove our result for $1324$, as in this case the
construction is particularly easy to describe. Let us write $a_n=\Av_n(1324)$, $b_n=\Av_{n,1}(1324)$,
$A(z)=A_{1324}(z)$, and $R=R_{1324}$. We have $0<R\leq 1$ by the
Marcus--Tardos theorem \cite{mt} and the fact that $a_n\geq 1$.

\begin{theorem}\label{main}
For all nonnegative integers $n$, we have
\begin{equation}\label{ineq}
 a_n\leq b_{n+1}.
\end{equation}
Furthermore, $A(R)<2$. In particular, $A(z)$ is not rational.
\end{theorem}

Let us first see why \eqref{ineq} alone implies that $A(z)$ is not
rational. Let $B(z)=B_{1324}(z)$. As $1324$ is skew
indecomposable, a permutation avoids $1324$ if and only if each of
its skew blocks avoids $1324$. Therefore,
\[
 A(z)=1+B(z)+B(z)^2+\cdots=\frac{1}{1-B(z)}.
\]
So if $0<r<R$, then $B(r)<1$. On the other hand, multiplying
\eqref{ineq} by $r^{n+1}$ and summing over all $n\geq 0$, we get
\[
 rA(r)\leq B(r)<1.
\]
Letting $r$ increase to $R$, we obtain $A(R)\leq 1/R<\infty$.
By Pringsheim's theorem, $R$ is a singularity of $A(z)$. If $A(z)$
were rational, this singularity would be a pole, a contradiction.

How will we prove \eqref{ineq}? Let us take a $1324$-avoiding
permutation of length $n$, and write down the list of its skew blocks.
We will turn this list into a single skew indecomposable $1324$-avoiding
permutation of length $n+1$ from which the list can be recovered.

In fact, we will carry out our construction for any list of nonempty
$1324$-avoiding permutations. It is this additional freedom that will
enable us to prove the stronger bound $A(R)<2$.

How will we know how many members our list had? We will insert
one new entry at the beginning of our permutation. We will see
that the entries larger than this first entry form a permutation
that has exactly as many skew blocks as there are members of our
list.

In Section~\ref{stair} we make a small change in the staircase
decomposition of Bevan, Brignall, Elvey Price and Pantone \cite{bbep}.
We use this decomposition to construct our map in Section~\ref{construction}
and to prove Theorem~\ref{main} in Section~\ref{proof}. In
Section~\ref{generalization} we extend our results to longer patterns.

In Section~\ref{expectation} we return to the question of how many
skew blocks a permutation has. For a skew indecomposable pattern $p$
of length at least two, if $A_p(z)$ were rational, then the
sequence of skew blocks would be supercritical, and the expected
number of skew blocks of a randomly selected $p$-avoiding permutation
of length $n$ would grow linearly in $n$. How far are we from this
situation? Theorem~\ref{shift} shows that the expected number of
skew blocks stays bounded whenever $\Av_n(p)\leq\Av_{n+c,1}(p)$
for some fixed positive integer $c$ and all $n\geq 0$. This applies
to every pattern in Theorem~\ref{general} with $c=1$. In fact, if
$q$ has length at least two, the probability of having at
least $j$ skew blocks is at most $C_p 2^{-j}$, independently of $n$.

In the course of the proof we obtain a result of independent
interest. In any infinite proper permutation class, the number of
permutations of length $n+1$ is at most a constant times the number
of permutations of length $n$. Finally, in Section~\ref{further}
we show why our construction fails if $q$ is sum decomposable.

\section{The staircase decomposition}\label{stair}
Let $u=u_1u_2\cdots u_k$ be a nonempty $1324$-avoiding permutation.
Plot $u$ as the set of points $(i,u_i)$. We will remove successive
nonempty sets of points $C_1,C_2,\ldots$, which we will call
\emph{cells}.

Let $C_1$ consist of all entries of $u$ that are at least as large
as $u_1$. For instance, if $u=41532$, then $C_1$ consists of the
entries $4$ and $5$. We will need the following two properties of $C_1$.

\begin{lemma}\label{top}
The entries of $C_1$ form a skew indecomposable $213$-avoiding
permutation.
\end{lemma}
\begin{proof}
Indeed, the first entry of $C_1$ is its smallest entry, so $C_1$ is
skew indecomposable. For the same reason, $u_1$ cannot be part of
a copy of $213$ in $C_1$. So if there were such a copy, then $u_1$
followed by that copy would be a $1324$ in $u$.
\end{proof}

In the greedy staircase decomposition of \cite[Section~2]{bbep},
one takes as many of the highest points as possible so that they
avoid $213$. This may result in a larger first cell. For instance,
if $u=41532$, then that rule would put $4,5,3$ and $2$ in the first
cell, and $4532$ is skew decomposable.

Starting with $C_2$, we follow the greedy rule of \cite{bbep}.
\begin{itemize}
\setlength\itemsep{1pt}
\item For even $i$, take as many of the leftmost remaining points
as possible so that the selected points avoid $132$.
\item For odd $i\geq 3$, take as many of the highest remaining
points as possible so that the selected points avoid $213$.
\end{itemize}
In either case take an initial segment in the indicated order.
We stop when no points remain.

The cells form a descending staircase, with $C_2$ below $C_1$,
$C_3$ to the right of $C_2$, $C_4$ below $C_3$, and so on. Thus
the first few cells are arranged as follows.
\[
\begin{array}{c@{\quad}c@{\quad}c@{\quad}c}
  C_1 & & &\\
  C_2 &C_3 & &\\
  & C_4&C_5&\\
  && C_6&\ddots
\end{array}
\qquad
\begin{aligned}
&\text{The upper cells (odd indices) avoid }213.\\
&\text{The lower cells (even indices) avoid }132.
\end{aligned}
\]

Let us verify that cells at least two steps apart are separated
in both coordinates. In particular, why must every entry of $C_1$
precede every entry of $C_3$, even with our new choice of $C_1$?

Suppose that $i$ is even and that some points remain after step $i$.
Let $x$ be the leftmost of these points. By the maximality of $C_i$,
there is a $132$ ending in $x$ whose first two entries belong to
$C_i$. Every point of $C_{i-1}$ is larger than all three entries
of this $132$. Hence every point of $C_{i-1}$ must precede $x$,
or a $1324$ would be obtained. This proves our claim for $C_1$
and $C_3$ by taking $i=2$.

Similarly, if $i\geq 3$ is odd, then the highest point left over,
if any, plays the role of the $1$ in a $213$ whose other two points
lie in $C_i$. Every entry of $C_{i-1}$ precedes this $213$, so all
entries of $C_{i-1}$ must be larger than its smallest entry.
It follows that if $j\geq i+2$, then all points of $C_i$ lie to
the left of and above all points of $C_j$.

For each consecutive pair $(C_i,C_{i+1})$, let us define a word
$w_i$ over the alphabet $\{i,i+1\}$ as follows.
\begin{itemize}
\setlength\itemsep{1pt}
\item If $i$ is odd, then read the points in the column formed by
$C_i$ and $C_{i+1}$ from left to right. Write an $i$ for each point
of $C_i$ and an $i+1$ for each point of $C_{i+1}$.
\item If $i$ is even, then read the points in the row formed by
$C_i$ and $C_{i+1}$ from top to bottom, again recording the index
of the cell to which each point belongs.
\end{itemize}

\begin{lemma}\label{first}
The word $w_i$ begins with $i$.
\end{lemma}
\begin{proof}
For $i=1$ this follows from our choice of $C_1$. If $i$ is even,
then the highest point available at the start of step $i$ must
belong to $C_i$. Indeed, it cannot be the last entry $x$ of the
$132$ described above, and if it followed $x$, then it would
complete that $132$ to a $1324$.

If $i\geq 3$ is odd, then the leftmost point available at the start
of step $i$ must belong to $C_i$. It cannot be the $1$ of the $213$
described above, since that $1$ has an entry to its left in $C_i$.
If it were left over, it would therefore precede and lie below
the whole $213$, giving a $1324$.
\end{proof}

\begin{example}\label{four}
Let $u=6257314$. We have $C_1=67$. The remaining entries, read from
left to right, are $25314$. As $253$ is a copy of $132$, we get
$C_2=25$. Of the remaining three entries, $3,1,4$, we can take
the highest two, but not all three, since $314$ is a copy of $213$.
So $C_3=34$ and $C_4=1$.
\begin{center}
\begin{minipage}{.42\linewidth}
\centering
\begin{tikzpicture}[x=.39cm,y=.39cm]
 \fill[black!6] (.5,5.5) rectangle (4.5,7.5);
 \fill[black!6] (4.5,1.5) rectangle (7.5,5.5);
 \draw[rulegray,thin] (.5,1.5) rectangle (7.5,5.5);
 \draw[rulegray,thin] (.5,5.5) rectangle (4.5,7.5);
 \draw[rulegray,thin] (4.5,.5) rectangle (7.5,5.5);
 \foreach \i/\j in {1/6,2/2,3/5,4/7,5/3,6/1,7/4}
   \fill (\i,\j) circle (2.1pt);
 \node[left] at (.5,6.5) {\small$C_1$};
 \node[left] at (.5,3.5) {\small$C_2$};
 \node[right] at (7.5,3.5) {\small$C_3$};
 \node[right] at (7.5,1) {\small$C_4$};
\end{tikzpicture}
\end{minipage}\hfill
\begin{minipage}{.55\linewidth}
Reading the first column, then the second row, and finally the
second column, we obtain
\[
 w_1=1221,\quad w_2=2332,\quad w_3=343.
\]
\end{minipage}
\end{center}
\end{example}

\section{The construction}\label{construction}

Let us take a list $(p_1,p_2,\ldots,p_m)$ of nonempty $1324$-avoiding
permutations of total length $n$. Apply the staircase decomposition
of Section~\ref{stair} to each of them. Let $C_i^{(j)}$ denote the
$i$th cell of $p_j$, and let $w_i^{(j)}$ be the word defined by
$C_i^{(j)}$ and $C_{i+1}^{(j)}$. If $p_j$ has fewer than $i$ cells,
then we set $C_i^{(j)}=\emptyset$. Note that Lemma~\ref{first}
continues to hold whenever $C_i^{(j)}$ is nonempty. Indeed, if
$C_{i+1}^{(j)}$ is empty, then $w_i^{(j)}$ consists entirely of
copies of the letter $i$.

Let us superimpose the staircases of our $m$ permutations by the
following two rules.
\begin{itemize}
\setlength\itemsep{1pt}
\item In each column concatenate the lists of points, read from left
to right, in the order $p_1,\ldots,p_m$. That is, first place the
entries of $p_1$ in that column, then, on their right, the entries
of $p_2$ in that column, and so on.
\item In each row concatenate the lists of points, read from top to
bottom, in the same order $p_1,\ldots,p_m$. That is, first place the
entries of $p_1$ in that row, then, below them, the entries of $p_2$
in that row, and so on.
\end{itemize}

The first rule determines the positions of all entries, and the
second rule determines their values. Each $p_j$ retains its pattern.
Let $C_i$ be the $i$th cell of the resulting staircase. Then $C_i$
is the skew sum of the nonempty members of the list
\[
 C_i^{(1)},C_i^{(2)},\ldots,C_i^{(m)}.
\]
Indeed, if $j<k$, then every point of $C_i^{(j)}$ lies to the left
of and above every point of $C_i^{(k)}$.

Finally, let us insert one new entry $x$ at the very beginning of
our permutation, so that all entries of $C_1$ are larger than $x$,
and all other entries are smaller than $x$. In other words, in the
permutation of length $n+1$ that we obtain, we have
\[
 x=n+1-|C_1|.
\]
We denote this permutation by $f(p_1,p_2,\ldots,p_m)$. We define
the image of the empty list to be the permutation $1$.

\begin{example}\label{twoinputs}
Let us take $(p_1,p_2)=(41352,2413)$. Reading the entries of
each cell from left to right, we get
\[
\begin{array}{c|ccc}
 & C_1^{(j)} & C_2^{(j)} & C_3^{(j)}\\ \hline
 p_1=41352 &45&13&2\\
 p_2=2413  &243&1&\emptyset
\end{array}
\]
Indeed, once we remove $4$ and $5$ from $p_1$, the remaining word
is $132$, so only its first two entries fit into $C_2^{(1)}$.
As $|C_1|=2+3=5$, our new entry is $x=10-5=5$. We obtain
\[
 f(41352,2413)=5,9,2,4,10,6,8,1,7,3.
\]
\begin{center}
\begin{minipage}{.47\linewidth}
\centering
\begin{tikzpicture}[x=.365cm,y=.365cm]
 \fill[black!6] (1.5,5.5) rectangle (9.5,10.5);
 \fill[black!6] (9.5,.5) rectangle (10.5,4.5);
 \draw[rulegray,thin] (1.5,5.5) rectangle (9.5,10.5);
 \draw[rulegray,thin] (1.5,.5) rectangle (10.5,4.5);
 \draw[rulegray,thin] (9.5,.5)--(9.5,4.5);
 \draw[rulegray,densely dotted] (1,5)--(10.5,5);
 \draw[rulegray,densely dotted] (1.5,8.5)--(9.5,8.5);
 \draw[rulegray,densely dotted] (5.5,5.5)--(5.5,10.5);
 \draw[rulegray,densely dotted] (5.5,.5)--(5.5,4.5);
 \fill (1,5) circle (2pt) node[left] {\small $x$};
 \foreach \i/\j in {2/9,3/2,4/4,5/10,10/3}
    \fill (\i,\j) circle (2.1pt);
 \foreach \i/\j in {6/6,7/8,8/1,9/7}
    \fill (\i-.17,\j-.17) rectangle (\i+.17,\j+.17);
 \node[left] at (1.5,8) {\small $C_1$};
 \node[left] at (1.5,2.5) {\small $C_2$};
 \node[right] at (10.5,2.5) {\small $C_3$};
\end{tikzpicture}
\end{minipage}\hfill
\begin{minipage}{.50\linewidth}
\small
The circles other than $x$ represent the entries of $p_1$, and the
squares represent those of $p_2$. In the first column we read the word
\[
 w_1^{(1)}w_1^{(2)}=12211121.
\]
In the second row we read the word
\[
 w_2^{(1)}w_2^{(2)}=2322.
\]
\end{minipage}
\end{center}
\smallskip

How could we recover $p_1$ and $p_2$ if we were given only the
permutation $5,9,2,4,10,6,8,1,7,3$?

First, the entries larger than the first entry are $9,10,6,8,7$.
These form $C_1$. Its two skew blocks are $9,10$ and $6,8,7$.
By Lemma~\ref{top}, these must be the two individual first cells.
So we know that our list has two members, and that
$|C_1^{(1)}|=2$ and $|C_1^{(2)}|=3$.

Next, the entries smaller than $5$, read from left to right, are
$2,4,1,3$. The longest initial segment of this word avoiding $132$
is $2,4,1$, since $2,4,3$ is a copy of $132$. So $C_2$ consists of
$2,4,1$, and $C_3$ consists of $3$.

We can now read the word $12211121$ in the first column. Since
$|C_1^{(1)}|=2$, the word $w_1^{(1)}$ contains exactly two copies
of the letter $1$. Furthermore, by Lemma~\ref{first}, $w_1^{(2)}$
begins with a $1$. So we cut just before the third $1$, obtaining
\[
 \underbrace{1221}_{w_1^{(1)}}\ \big|\
 \underbrace{1121}_{w_1^{(2)}}.
\]
Counting the letters $2$ in the two parts, we see that
$|C_2^{(1)}|=2$ and $|C_2^{(2)}|=1$. Therefore, in the second row,
we cut just before the third $2$, obtaining
\[
 \underbrace{232}_{w_2^{(1)}}\ \big|\
 \underbrace{2}_{w_2^{(2)}}.
\]
In particular, the last entry, $3$, belongs to $p_1$. We have
recovered the two subsequences $9,2,4,10,3$ and $6,8,1,7$. Replacing
the smallest entry in each of them by $1$, the next smallest by $2$,
and so on, we get $41352$ and $2413$, as claimed.
\end{example}

\begin{lemma}\label{recover}
The permutation $f(p_1,p_2,\ldots,p_m)$ uniquely determines the list
$(p_1,p_2,\ldots,p_m)$.
\end{lemma}

\begin{proof}
The permutation $1$ comes from the empty list. Otherwise, let $x$
be the first entry of the given permutation. The entries larger than
$x$ form $C_1$. By Lemma~\ref{top}, each of the cells $C_1^{(j)}$
is skew indecomposable. As $C_1$ is their skew sum, its skew blocks
are precisely
\[
 C_1^{(1)},C_1^{(2)},\ldots,C_1^{(m)},
\]
in this order. This recovers $m$ and all the individual first cells.

We claim that if we remove $x$ and $C_1$, then the greedy procedure
of Section~\ref{stair}, starting at step $2$, will recover the cells
$C_2,C_3,\ldots$ of the combined staircase.

Indeed, $C_2$ is an initial segment of the remaining word, and it
avoids $132$, since it is a skew sum of $132$-avoiding permutations.
Why is it the longest such initial segment? If there is a point
immediately following $C_2$, let $y$ be that point, and let it come
from $p_j$. Then $y$ was also the first point that did not fit into
$C_2^{(j)}$ when we decomposed $p_j$. This follows since the relative
order of the positions of the entries of $p_j$ has not changed.
So two entries of $C_2^{(j)}$, followed by $y$, form a $132$.
These same three entries show that we cannot add $y$ to $C_2$.

The same argument works at every even step. At an odd step $i\geq 3$,
we read the remaining points from top to bottom. The cell $C_i$ is
a skew sum of $213$-avoiding permutations, so it avoids $213$. If
any points are left over, the highest of them forms a $213$ with
two points of $C_i$ coming from its own permutation. This proves
our claim.

Finally, suppose that we know the sizes of $C_i^{(1)},\ldots,C_i^{(m)}$.
The word on cells $i$ and $i+1$ is the concatenation
\[
 w_i^{(1)}w_i^{(2)}\cdots w_i^{(m)}.
\]
If $C_i^{(j)}$ is empty, then so is $C_{i+1}^{(j)}$, and we may
skip $p_j$. Otherwise, $w_i^{(j)}$ begins with $i$ and contains
exactly $|C_i^{(j)}|$ copies of $i$. Hence, once we have counted
that many copies of $i$, we cut just before the next $i$, or at
the end of the word if there is no such $i$.

This tells us which entries of $C_{i+1}$ belong to each $p_j$,
and in particular gives us the sizes of all the cells $C_{i+1}^{(j)}$.
Continuing in this way, we recover all the entries belonging to
each $p_j$, and hence $p_j$ itself.
\end{proof}

\section{Proof of Theorem~\ref{main}}\label{proof}

\begin{lemma}\label{avoid}
The permutation $f(p_1,p_2,\ldots,p_m)$ avoids $1324$.
\end{lemma}
\begin{proof}
Every upper cell avoids $213$, and every lower cell avoids $132$.
Indeed, each cell is a skew sum of the corresponding parts of the
original permutations, and neither forbidden triple can straddle
a skew sum.

Suppose there were a $1324$. It cannot contain $x$, since then the
other three entries would form a $213$ in $C_1$. Its first and last
entries form an increasing pair, so they must share a row or a column.
Indeed, cells at least two steps apart are separated in both coordinates,
with the earlier one above and to the left of the later one.
All four entries then lie in that row or column, since their values
or their positions lie between those of the two endpoints.

One cell cannot contain the occurrence. In a column, three points
in the upper cell would form a $213$, and three in the lower cell
would form a $132$. In a row the left cell is a lower cell and
the right cell is an upper cell, giving the same exclusions.

Thus exactly two of the four entries lie in each cell. They form an
increasing pair in each cell, and the cells alternate in the reading
order. Indeed, in a column, reading the four entries from left to right,
we obtain lower, upper, lower, upper. In a row, reading them from top
to bottom, we obtain right, left, right, left.

Each increasing pair lies in a single $p_j$ because the parts of a
cell are in skew order. On the other hand, in a row or column, the
entries of different members of our list occupy disjoint consecutive
segments in the reading order. Alternation therefore forces all four
points to belong to the same $p_j$, a contradiction.
\end{proof}

\begin{lemma}\label{connected}
If each of $p_1,p_2,\ldots,p_m$ is skew indecomposable, then so is
$f(p_1,p_2,\ldots,p_m)$.
\end{lemma}
\begin{proof}
Suppose that we could cut $f(p_1,p_2,\ldots,p_m)$ into two nonempty
parts so that all entries of the first part were larger than all
entries of the second part. The entry $x$ would be in the first part,
so all entries of $C_1$ would also be in the first part. In particular,
the first part would contain at least one entry of each $p_j$.
Now take any entry of the second part, say an entry of $p_j$.
Then our cut would cut $p_j$ into two nonempty parts in skew order,
contradicting our assumption.
\end{proof}

\begin{proof}[Proof of Theorem~\ref{main}]
Let $w$ be a $1324$-avoiding permutation of length $n$, and let
\[
 w=p_1\ominus p_2\ominus\cdots\ominus p_m
\]
be its decomposition into skew blocks. Set $g(w)=f(p_1,p_2,\ldots,p_m)$.
For instance, both permutations in Example~\ref{twoinputs} are skew
indecomposable. So the example shows that
\[
 g(857962413)=f(41352,2413)=5,9,2,4,10,6,8,1,7,3.
\]
By Lemmas~\ref{avoid} and~\ref{connected}, the permutation $g(w)$
is a skew indecomposable $1324$-avoiding permutation of length $n+1$.
By Lemma~\ref{recover}, we can recover the list of skew blocks of $w$
from $g(w)$, and hence we can recover $w$. This proves \eqref{ineq}
and, by the argument following Theorem~\ref{main}, the nonrationality
of $A(z)$.

In particular, we already know that $A(R)$ is finite. Let us now
use all lists of nonempty $1324$-avoiding permutations. The generating
function for lists of $m$ such permutations, counted by their total
length, is $(A(z)-1)^m$. As $f$ adds one entry, Lemmas~\ref{recover}
and~\ref{avoid} imply that for all $n\geq 0$,
\[
 [z^n]\sum_{m\geq 0}(A(z)-1)^m\leq a_{n+1}.
\]
Note that we can sum over all $m$ since the image determines $m$.
Let $c_{n,m}=[z^n](A(z)-1)^m$ be the number of lists of $m$
members of total length $n$. Multiplying by $R^{n+1}$ and summing
over all $n\geq 0$, we get
\[
\begin{aligned}
 A(R)-1&\geq R\sum_{n\geq 0}\sum_{m=0}^n c_{n,m}R^n
       =R\sum_{m\geq 0}\sum_{n\geq m}c_{n,m}R^n\\
       &=R\sum_{m\geq 0}(A(R)-1)^m.
\end{aligned}
\]
We can change the order of summation since all terms are nonnegative.
Note that $n\geq m$ since each member of the list is nonempty.
As $A(R)$ is finite, the geometric series on the right converges, so
$A(R)-1<1$, proving our claim.
\end{proof}

\begin{corollary}\label{twice}
For all positive integers $n$, we have
\begin{align}
 b_{n+1}&\geq 2a_n-a_{n-1},\label{twiceone}\\
 \sum_{\ell=1}^n 2^\ell\Av_{n,\ell}(1324)&\leq a_{n+1}.
 \label{twiceall}
\end{align}
\end{corollary}
\begin{proof}
Note that if our list is nonempty, then $f(p_1,\ldots,p_m)$ starts
with an ascent. Indeed, its second entry is in $C_1$, so it is
larger than $x$. If we interchange the first two entries, then the
resulting permutation still avoids $1324$. Any new copy of $1324$
would have to contain both of the interchanged entries, and this is
impossible since $1324$ starts with an ascent. So we have two disjoint
sets of images, one starting with an ascent and the other with a descent.

If the members of our list are the skew blocks of $w$, then the
interchange can create a skew cut only after the first entry.
This happens precisely when the second entry of $g(w)$ is its largest
entry. Now the second entry of $g(w)$ is the first entry of
$C_1^{(1)}$, and $C_1^{(1)}$ contains the largest
entry of $g(w)$. So the cut is possible precisely when $p_1$ starts
with its largest entry. But $p_1$ is skew indecomposable,
so this happens if and only if $p_1$ has length one. There are $a_{n-1}$
such permutations $w$, proving \eqref{twiceone}.

Now consider all lists. In how many ways can a $1324$-avoiding
permutation $w$ with $\ell$ skew blocks be written as the skew sum
of the members of a list? We can keep or remove each of the $\ell-1$ cuts between consecutive
skew blocks, so there are $2^{\ell-1}$ such lists. For instance, $321$
gives rise to the four lists
\[
 (321),\quad (1,21),\quad (21,1),\quad (1,1,1).
\]
Each list determines $w$ by taking the skew sum of its members.
Since each list gives us two distinct images,  each $w$ with $\ell$
skew blocks accounts for $2\cdot 2^{\ell-1}=2^\ell$ permutations of
length $n+1$. (Note that the images do not have to be indecomposable, so 
both images are always good.) This proves \eqref{twiceall}.
\end{proof}

\section{A generalization}\label{generalization}

What properties of the pattern $1324$ did we use in our proof of
Theorem~\ref{main}? It is clear that it was important that the first
entry of our pattern was its smallest entry, and that its last entry
was its largest entry. Let us now see what we need to assume about
the remaining entries.

Recall that if $u$ and $v$ are permutations of lengths $a$ and $b$,
respectively, then their \emph{direct sum} $u\oplus v$ is the
permutation obtained by writing $u$ followed by $v$, after adding
$a$ to each entry of $v$. So a permutation is sum indecomposable
if it cannot be written as the direct sum of two nonempty permutations.

\begin{theorem}\label{general}
Let $q$ be a nonempty sum indecomposable permutation, and let
$p=1\oplus q\oplus 1$. Then for all $n\geq 0$, we have
\begin{equation}\label{generalineq}
 \Av_n(p)\leq\Av_{n+1,1}(p).
\end{equation}
Furthermore, $A_p(R_p)\leq 2$, with equality if and only if $q=1$.
In particular, $A_p(z)$ is not rational.
\end{theorem}

\begin{proof}
If $q=1$, then $p=123$. It is well known that $\Av_n(123)$ is
the $n$th Catalan number \cite{walk}. Hence
\[
 A_p(z)=\frac{1-\sqrt{1-4z}}{2z},\qquad
 A_p(z)=1+zA_p(z)^2.
\]
So $R_p=1/4$ and $A_p(R_p)=2$. As $123$ is skew indecomposable,
we also have
\[
 B_p(z)=1-\frac{1}{A_p(z)}=zA_p(z),
\]
giving equality in \eqref{generalineq}.

For the rest of the proof, let $q$ have length at least two.
Note that $q$ does not start with its smallest entry and does not
end in its largest entry, since either property would make $q$
sum decomposable.

Let $u=u_1u_2\cdots u_k$ be a nonempty $p$-avoiding permutation.
We choose $C_1$ exactly as we did in Section~\ref{stair}, taking
all entries that are at least as large as $u_1$. We claim that
$C_1$ avoids $q\oplus 1$. Indeed, $u_1$ cannot be part of a copy
of $q\oplus 1$ in $C_1$, since $q$ does not start with its smallest
entry. But then $u_1$ followed by such a copy would be a copy of
$p$ in $u$. As before, $C_1$ is skew indecomposable.

At each even step take as many of the leftmost remaining entries
as possible so that they avoid $1\oplus q$. At each odd step
$i\geq 3$ take as many of the highest remaining entries as possible
so that they avoid $q\oplus 1$.

Suppose that after an even step $i$ some entries remain, and let
$y$ be the leftmost of them. Then $y$ is the last entry in a copy
of $1\oplus q$ whose other entries belong to $C_i$. As $y$ is not
the largest entry of this copy, the largest entry available at the
start of the step must belong to $C_i$. Otherwise it would follow
$y$ and complete a copy of $p$. Also, all entries of $C_{i-1}$ are
larger than all entries of this copy, so they must all precede $y$.

Similarly, after an odd step $i\geq 3$, the highest remaining entry
$x$, if any, plays the role of the smallest entry in a copy of
$q\oplus 1$ whose other entries belong to $C_i$. In particular,
some entry of this copy precedes $x$. If the leftmost entry
available at the start of this step did not belong to $C_i$, it
would therefore precede the whole copy and be smaller than $x$,
completing a copy of $p$. Furthermore, all entries of $C_{i-1}$
precede this copy, so they must all be larger than $x$.

This proves both Lemma~\ref{first} and the separation of nonadjacent
cells in this more general setting. Let us now superimpose the
staircases of the members of a list of nonempty $p$-avoiders and
insert one new entry at the beginning, just as in
Section~\ref{construction}.

Every upper cell avoids $q\oplus 1$, and every lower cell avoids
$1\oplus q$. Indeed, these properties are preserved under taking
skew sums, since $q\oplus 1$ ends in its largest entry and
$1\oplus q$ starts with its smallest entry. Therefore, the proof
of Lemma~\ref{recover} goes through without change. In particular,
at each step $i\geq 2$, the first entry that we cannot add to $C_i$
still forms the forbidden pattern for that cell with entries from
the same member of the list.

It remains to prove the analogue of Lemma~\ref{avoid}. Suppose
that the resulting permutation contains a copy of $p$. This copy
cannot contain the new first entry, since $C_1$ avoids $q\oplus 1$.
As the first and last entries of our copy form an increasing pair,
the entire copy must lie in a single row or column.

It must use both cells, and each cell must contain at least two
entries of the copy. Indeed, in a column, deleting the smallest entry
would leave a copy of $q\oplus 1$ in the upper cell if only one entry
were in the lower cell. Similarly, deleting the largest entry rules out
having just one entry in the upper cell. In a row the same argument
applies to the first and last entries, respectively.

In either case, the part of the copy in the lower cell starts with
its smallest entry, and the part in the upper cell ends in its largest
entry. Hence both parts are skew indecomposable. It follows that
within each cell all entries of our copy come from a single member
of the list.

Could these two members be different? If they were, then the two
parts would occur in two separate groups in the reading order.
In a column this would mean that all the lower entries precede all
the upper entries, since the first entry is the smallest. In a row
it would mean that all the entries on the right are larger than all
those on the left, since the last entry is the largest. In either
case, we would have $p=v\oplus w$, where both $v$ and $w$ have
length at least two. Deleting the first and last entries of $p$
would then express $q$ as a direct sum of two nonempty permutations,
a contradiction. So the entire copy would have to be in one member
of our list, which is impossible.

Finally, the proof of Lemma~\ref{connected} did not use any property
of $1324$. Applying our map to the list of skew blocks proves
\eqref{generalineq}. As $p$ is skew indecomposable, the argument
following Theorem~\ref{main} now proves that $A_p(R_p)$ is finite
and $A_p(z)$ is not rational. Using all lists as in the proof of
Theorem~\ref{main}, we obtain
\[
 R_p\sum_{m\geq 0}(A_p(R_p)-1)^m\leq A_p(R_p)-1<\infty,
\]
so $A_p(R_p)<2$.
\end{proof}

\begin{example}
Taking $q=321$, we obtain $p=14325$. In a column, the entries of a
hypothetical copy of $14325$, read from left to right, would give
either $LUULU$ or $LULLU$, where $L$ stands for the lower cell
and $U$ for the upper cell. So the two parts need no longer alternate,
but neither can they occur in two separate groups. More generally,
we can take $q$ to be any decreasing permutation of length at least
two, obtaining the patterns $1324$, $14325$, $154326$, and so on.
\end{example}

\begin{corollary}\label{samegrowth}
Let $p$ be as in Theorem~\ref{general}. Then
\[
 \lim_{n\to\infty}\sqrt[n]{\Av_{n,1}(p)}
 =\lim_{n\to\infty}\sqrt[n]{\Av_n(p)}=\frac{1}{R_p}.
\]
In particular, the skew indecomposable $1324$-avoiding permutations
have the same exponential growth rate as all $1324$-avoiding permutations.
\end{corollary}
\begin{proof}
As the skew sum of two $p$-avoiders avoids $p$, we have
$\Av_{m+n}(p)\geq\Av_m(p)\Av_n(p)$. So the second limit exists by
Fekete's lemma and equals $1/R_p$. Now our claim follows from
\[
 \Av_{n-1}(p)\leq\Av_{n,1}(p)\leq\Av_n(p),
\]
where the first inequality is \eqref{generalineq}.
\end{proof}

\section{The expected number of skew blocks}\label{expectation}

Let $p$ be a skew indecomposable pattern of length at least two.
Let $K_n$ be the number of skew blocks of a uniformly chosen
$p$-avoiding permutation of length $n$. How can we compute the
expected value of $K_n$?

Let us distinguish one skew block of a $p$-avoiding permutation.
The entries preceding that block form an arbitrary $p$-avoiding
permutation, possibly empty, and so do the entries following it.
Conversely, we can choose these three permutations independently,
since their skew sum avoids $p$. Therefore, the generating function
for permutations with one distinguished skew block is
\begin{equation}\label{marked}
 \sum_{n\geq 1}\Av_n(p)\mathbb E[K_n]z^n
 =A_p(z)B_p(z)A_p(z)=A_p(z)^2-A_p(z),
\end{equation}
where the last equality follows from $A_p(z)=1/(1-B_p(z))$.

What would happen if $A_p(z)$ were rational? Then
$B_p(z)=1-1/A_p(z)$ would also be rational. Hence, by
\cite[Theorem~6.3]{bona}, the relation $A_p(z)=1/(1-B_p(z))$
would be \emph{supercritical}, that is, the radius of convergence
of $B_p(z)$ would be strictly larger than $R_p$.

Since the coefficient of $z$ in $B_p(z)$ is $1$, the series
$B_p(z)$ is strongly aperiodic. So the theorem of Flajolet and
Sedgewick on supercritical sequences \cite[Theorem~V.1]{fs},
applied to the sequence of skew blocks, would give
\[
 \mathbb E[K_n]=\frac{n}{R_p B_p'(R_p)}+O(1).
\]
In particular, the expected number of skew blocks would grow
linearly in $n$.

What happens for $1324$? Dividing \eqref{twiceall} by $a_n$, we get
\[
 2^{\mathbb E[K_n]}\leq \mathbb E[2^{K_n}]
 =\sum_{\ell=1}^n 2^\ell\frac{\Av_{n,\ell}(1324)}{a_n}
 \leq \frac{a_{n+1}}{a_n},
\]
where the first inequality is Jensen's inequality. By the ratio
limit theorem of Atapour and Madras \cite{am}, the last expression
converges to $1/R_{1324}$. So even $\mathbb E[2^{K_n}]$ stays
bounded.

To extend this argument to the other patterns of
Theorem~\ref{general}, we only need an upper bound on the ratio
of two consecutive terms. Such a bound holds in considerable
generality. Recall that a \emph{permutation class} is a set of
permutations closed under taking patterns. It is \emph{proper}
if it does not contain all permutations.

\begin{lemma}\label{ratios}
Let $\mathcal C$ be an infinite proper permutation class, and
let $\mathcal C_n$ be the set of its members of length $n$. Then
there is a constant $D$ depending only on $\mathcal C$ such that
\[
 |\mathcal C_{n+1}|\leq D|\mathcal C_n|
\]
for all $n\geq 1$.
\end{lemma}
\begin{proof}
Choose a permutation $p$ that does not belong to $\mathcal C$.
Then every member of $\mathcal C$ avoids $p$. By the Marcus--Tardos
theorem \cite{mt}, we can choose a constant $c$ so that every $m$
by $m$ zero-one matrix avoiding the permutation matrix of $p$
has at most $cm$ ones.
Fix an integer $k>2c$. Divide the positions of a member of $\mathcal C_{n+1}$ into consecutive intervals of length
$k$, except that the last interval may be shorter. Do the same
with the values. This divides the plot of our permutation into
$m^2$ rectangles, where $m=\lceil(n+1)/k\rceil$.

Put a $1$ in each nonempty rectangle and a $0$ in each empty
one. The resulting matrix avoids the permutation matrix of $p$.
Indeed, otherwise choosing one point in each rectangle corresponding
to a $1$ of that copy would give a copy of $p$ in our permutation.
So at most $cm$ rectangles are nonempty.

In each nonempty rectangle, let us set aside its leftmost point.
We can now choose a point that we did not set aside in at least
$n+1-cm$ ways, which is at least $(n+1)/2$ for all sufficiently
large $n$. Delete the chosen point, and mark the point set aside
in its rectangle. Replacing the remaining entries by their ranks,
we obtain a member of $\mathcal C_n$ with one marked entry.

Given the resulting permutation of length $n$ and its marked entry,
where can we reinsert the deleted point? It was to the right of the
marked point, at most $k-1$ positions away. Similarly, its value
was either among the $k-1$ closest values above the marked entry
or among the $k-1$ closest values below it. Thus there are at most
$k-1$ choices for the position of the inserted entry and at most
$2(k-1)$ choices for its rank. So for all
sufficiently large $n$ we have
\[
 \frac{n+1}{2}|\mathcal C_{n+1}|\leq 2n(k-1)^2|\mathcal C_n|.
\]
Thus $D=4(k-1)^2$ suffices for all sufficiently large $n$. Since
$\mathcal C$ is infinite and closed under taking patterns, each
$\mathcal C_n$ is nonempty. Increasing $D$ if necessary takes care
of the finitely many remaining values of $n$.
\end{proof}

How much of our construction do we need in order to show that
the expected number of skew blocks stays bounded? It turns out
that for this purpose even the following weakening of
\eqref{generalineq} suffices.

\begin{theorem}\label{shift}
Let $p$ be a skew indecomposable pattern of length at least two.
Suppose that there is a positive integer $c$ so that for all
$n\geq 0$ we have
\[
 \Av_n(p)\leq\Av_{n+c,1}(p).
\]
Then for all $n\geq 1$ we have
\[
 \mathbb E[K_n]\leq\frac{\Av_{n+c}(p)}{\Av_n(p)}-1.
\]
In particular, the expected number of skew blocks of a uniformly
chosen $p$-avoiding permutation of length $n$ is bounded by a
constant independent of $n$.
\end{theorem}
\begin{proof}
Our assumption says that $z^c A_p(z)\leq B_p(z)$ coefficientwise.
Multiplying both sides by $A_p(z)$, we get
\[
 z^c A_p(z)^2\leq A_p(z)B_p(z)=A_p(z)-1.
\]
Comparing coefficients of $z^{n+c}$ and using \eqref{marked},
we obtain
\[
 \Av_n(p)\bigl(\mathbb E[K_n]+1\bigr)
 =[z^n]A_p(z)^2\leq\Av_{n+c}(p).
\]
This proves our first assertion. To prove the second, let $D$
be the constant of Lemma~\ref{ratios} for the class of $p$-avoiding
permutations. Then
\[
 \frac{\Av_{n+c}(p)}{\Av_n(p)}
 =\prod_{i=0}^{c-1}\frac{\Av_{n+i+1}(p)}{\Av_{n+i}(p)}
 \leq D^c.\qedhere
\]
\end{proof}

For instance, let $p$ be a skew indecomposable pattern that does
not end in its largest entry. Appending $n+1$ to a $p$-avoiding
permutation of length $n$ gives a skew indecomposable $p$-avoiding
permutation. So Theorem~\ref{shift} applies with $c=1$. Similarly,
if $p$ does not start with its smallest entry, we can increase
each entry by one and insert a new $1$ at the beginning.

\begin{example}
Let $q$ be a pattern of length at least three ending in its largest
entry, and suppose that we can take $c=1$ in Theorem~\ref{shift}.
This is the case, for instance, if $q$ does not start with its
smallest entry, by the preceding paragraph, or if $q$ is one of
the patterns in Theorem~\ref{general}.

What bound does Theorem~\ref{shift} give us when the ratio limit
theorem of Atapour and Madras \cite{am} applies to $q$? This
includes, in particular, all patterns of length at most five.
In that case we have
\[
 \limsup_{n\to\infty}\mathbb E[K_n]
 \leq\lim_{n\to\infty}\frac{\Av_{n+1}(q)}{\Av_n(q)}-1
 =\frac{1}{R_q}-1.
\]
For instance, if $q=123$, then $R_q=1/4$, so we get the upper
bound $3$. This bound is best possible. Indeed, as we will see
in Example~\ref{catalanblocks}, $\mathbb E[K_n]=3n/(n+2)$,
which tends to $3$ from below.
\end{example}

For the patterns $p=1\oplus q\oplus 1$ of Theorem~\ref{general},
we can say more if $q$ has length at least two.

\begin{corollary}\label{expected}
Let $p=1\oplus q\oplus 1$ be as in Theorem~\ref{general}, and let
$K_n$ be the number of skew blocks of a uniformly chosen $p$-avoiding
permutation of length $n$. Then $\mathbb E[K_n]$ is bounded by a
constant depending only on $p$. In fact, if $q$ has length at least
two, then so is $\mathbb E[2^{K_n}]$.
\end{corollary}

\begin{proof}
The first assertion follows from Theorem~\ref{shift} with $c=1$,
by \eqref{generalineq}. Now let $q$ have length at least two.
How many
$p$-avoiding permutations of length $n+1$ can we obtain from a
$p$-avoiding permutation of length $n$ having $\ell$ skew blocks?

As in the proof of Corollary~\ref{twice}, we can group the skew
blocks into a list in $2^{\ell-1}$ ways. The proof of
Theorem~\ref{general} shows that we can apply our map $f$ to each
such list. For each list $L$ we take both $f(L)$ and the permutation
obtained by interchanging its first two entries. The latter still
avoids $p$ since $p$ starts with an ascent. The first two entries
tell us whether we made the interchange, and then we can recover
$L$, and hence the original permutation. So for $n\geq 1$ we get
\[
 \mathbb E[2^{K_n}]
 =\frac{\sum_{\ell=1}^n 2^\ell\Av_{n,\ell}(p)}{\Av_n(p)}
 \leq\frac{\Av_{n+1}(p)}{\Av_n(p)}.
\]

Applying Lemma~\ref{ratios} to the class of $p$-avoiding
permutations gives $\mathbb E[2^{K_n}]\leq D$. Hence
$\mathbb E[K_n]\leq\log_2 D$ by Jensen's inequality. Furthermore,
for every positive integer $j$ we have
\[
 2^j\Pr(K_n\geq j)\leq\mathbb E[2^{K_n}]\leq D.
\]

\end{proof}

\begin{example}\label{catalanblocks}
Can we conclude from the hypothesis of Theorem~\ref{shift} that
$\mathbb E[2^{K_n}]$ is bounded as well? The pattern $p=123$
shows that the answer is negative. Indeed, as we saw in the proof
of Theorem~\ref{general}, we have $B_p(z)=zA_p(z)$. So we have
equality in the hypothesis of Theorem~\ref{shift} with $c=1$,
and hence throughout the coefficient comparison in its proof.
Writing $C_n$ for the $n$th Catalan number, we get
\[
 \mathbb E[K_n]=\frac{C_{n+1}}{C_n}-1=\frac{3n}{n+2}<3.
\]

On the other hand, let us color each skew block independently
red or blue. A permutation with $\ell$ skew blocks can be colored
in $2^\ell$ ways. So the generating function for these colored
permutations, including the empty permutation, is
\[
 \sum_{\ell\geq 0}(2B_p(z))^\ell
 =\frac{1}{1-2zA_p(z)}
 =\frac{1}{\sqrt{1-4z}}
 =\sum_{n\geq 0}\binom{2n}{n}z^n.
\]
Consequently, for all $n\geq 1$ we have
\[
 \mathbb E[2^{K_n}]=\frac{\binom{2n}{n}}{C_n}=n+1.
\]
\end{example}

Thus, for every pattern in Theorem~\ref{general}, the expected
number of skew blocks stays bounded even as the length of the
permutation tends to infinity. Since rationality would imply
linear growth, this gives another proof that $A_p(z)$ is not rational.

\section{Further directions}\label{further}

What happens if $q$ is sum decomposable? We will show that for
every such $q$, there is a $p$-avoiding permutation whose image
under our map contains $p=1\oplus q\oplus 1$.

Indeed, let $q=\alpha\oplus\beta$, where $\alpha$ and $\beta$ are
nonempty. Let us take the two permutations
\[
 u=(1\ominus(1\oplus\alpha))\oplus 1,\qquad
 v=1\oplus\beta\oplus 1.
\]
Both $u$ and $v$ are skew indecomposable, since they end in their
largest entry. Both avoid $p$. Indeed, $v$ is shorter than $p$, and
so is $u$ unless $\beta$ has length one. In the latter case $u$ has
the same length as $p$, but does not start with its smallest entry.

Let us apply the construction of Section~\ref{generalization} to
the two skew blocks of $u\ominus v$, which avoids $p$ since $p$
is skew indecomposable. The first cell of $u$ consists
of its first and last entries. All its other entries fit into its
second cell, since they form a copy of $1\oplus\alpha$, which is
shorter than $1\oplus q$. On the other hand, all entries of $v$
belong to its first cell, since $v$ starts with its smallest entry.

When we superimpose the two staircases, all entries of the second
cell of $u$ precede all entries of the first cell of $v$, since we
read $u$ before $v$ in the first column. They are also smaller than
all entries of that cell of $v$. So taking the second cell of $u$
and all but the first entry of $v$, we obtain a copy of
\[
 (1\oplus\alpha)\oplus(\beta\oplus 1)=p.
\]

\begin{example}
Let $\alpha=\beta=21$. Then $q=2143$ and $p=132546$. We have
$u=41325$ and $v=1324$. The construction gives
\[
 f(41325,1324)=4,9,\mathbf{1},\mathbf{3},\mathbf{2},10,5,
                  \mathbf{7},\mathbf{6},\mathbf{8},
\]
where the entries in boldface form a copy of $132546$.
\end{example}

Some cases in which $q$ is sum decomposable are already covered
by \cite{bona}. Indeed, if $q$ starts with its smallest entry, then
$p$ starts with $12$. Replacing this initial $12$ by $21$ yields a
pattern $p'$ for which $A_p(z)=A_{p'}(z)$. Since $p'$ does not start
with $1$, the result of \cite{bona} implies that $A_p(z)$ is not
rational. By symmetry, the same argument applies if $q$ ends with its
largest entry.

Thus, up to reversal, the shortest pattern of length at least three
for which the nonrationality question remains open is $132546$.
Can we find an injection from the set of $132546$-avoiding permutations
of length $n$ into the set of skew indecomposable $132546$-avoiding
permutations of length $n+1$? In fact, an affirmative answer with $n+1$
replaced by $n+c$ for any fixed positive integer $c$ would suffice
to prove nonrationality. Indeed, for $p=132546$ and $0<r<R_p$, we
would then have
\[
 r^c A_p(r)\leq B_p(r)<1.
\]

\end{document}